\documentclass{article}
\usepackage{amsmath, amssymb, amscd, amsthm, amsfonts}
\usepackage{graphicx}
\usepackage{mathrsfs}
\usepackage{hyperref}
\usepackage{color}

\newcommand{\vr}{\vec r}
\newcommand{\out}{N^+}
\newcommand{\inn}{N^-}
\newcommand{\Sub}{\operatorname{Sub}_1}
\newcommand{\supp}{\operatorname{supp}}
\newcommand{\cB}{\mathcal{B}}
\newcommand{\cP}{\mathcal{P}}
\newcommand{\cW}{\mathcal{W}}

\newtheorem{theorem}{Theorem}[section]

\newtheorem{lemma}[theorem]{Lemma}

\newtheorem{conjecture}[theorem]{Conjecture}

\newtheorem{definition}[theorem]{Definition}

\newtheorem{claim}{Claim}

\title{Subdivided acyclic digraphs have linear\\ oriented Ramsey numbers}
\author{Jiangdong Ai\thanks{School of Mathematical Sciences and LPMC, Nankai University, Tianjin 300071, China. {\tt jd@nankai.edu.cn}.}
\hspace{2mm}
Yaojun Chen\thanks{School of Mathematics, Nanjing University, Nanjing 210093, P.R. China. {\tt yaojunc@nju.edu.cn}.}
\hspace{2mm}
Jie Han\thanks{School of Mathematics and Statistics, Beijing Institute of Technology, Beijing, China. {\tt han.jie@bit.edu.cn}.}
\\
Junying Lu\thanks{School of Mathematics and Statistics, Nanjing University of Science and Technology, Nanjing 210094, P.R. China. {\tt junyinglu@njust.edu.cn}.}
\hspace{2mm}
Yongtang Shi\thanks{Center for Combinatorics and LPMC, Nankai University, Tianjin 300071, China. {\tt shi@nankai.edu.cn}.}
\hspace{2mm}
Raphael Yuster\thanks{Department of Mathematics, University of Haifa, Haifa 3498838, Israel. {\tt raphael.yuster@gmail.com}.}
}

\begin{document}

\maketitle

\begin{abstract}
For an acyclic oriented graph $H$, the oriented Ramsey number $\vr(H)$ is the least integer $N$ such that every tournament on $N$ vertices contains a copy of $H$.
We prove that if $H$ is obtained from an acyclic digraph, possibly with parallel arcs, by replacing each arc with a directed path of length at least two, with all internal vertices new and pairwise distinct, then $\vr(H)\le 546|V(H)|$.
This answers a question of Dragani\'c, Munh\'a Correia, Sudakov and Yuster and provides a tournament analogue of Alon's theorem that subdivided graphs have linear Ramsey numbers.
Our proof uses the minimax theorem for zero-sum games with capacity constraints to construct a sequence of vertex weightings for a single application of Hall's theorem.
\end{abstract}

\section{Introduction}\label{sec:intro}

A {\em tournament} is an orientation of a complete graph, and an {\em oriented graph} is a subdigraph of a tournament. A digraph is {\em acyclic} if it contains no directed cycle. Let $T_k$ denote the transitive tournament on $k$ vertices, that is, the unique acyclic tournament on $k$ vertices. For a digraph $D$, we use $V(D)$ and $A(D)$ to denote its vertex set and its arc set, respectively. We refer readers to \cite{BJG} for the standard terminology and notation not introduced in this paper.

For an oriented graph $H$, the {\em oriented Ramsey number} $\vr(H)$ is the minimum integer $N$ such that every tournament on $N$ vertices contains a copy of $H$. Since transitive tournaments contain no directed cycles, $\vr(H)$ is finite only if $H$ is acyclic. On the other hand, every acyclic oriented graph on $k$ vertices is a subdigraph of $T_k$, and Stearns \cite{Stearns} proved that $\vr(T_k)\le 2^{k-1}$. Thus, $\vr(H)$ is finite if and only if $H$ is acyclic. Erd\H{o}s and Moser \cite{ErdosMoser} proved that $\vr(T_k)\ge 2^{k/2-1}$, so $\vr(T_k)$ is exponential in $k$. It is therefore natural to ask which sparse acyclic digraphs have oriented Ramsey numbers that are linear in the number of vertices.

For undirected graphs, the corresponding problem has a long history. Burr and Erd\H{o}s \cite{BurrErdos} conjectured that, for every fixed $d$, the Ramsey number of a $d$-degenerate graph is linear in the number of its vertices. Chv\'atal, R\"odl, Szemer\'edi and Trotter \cite{CRST} proved that graphs of bounded maximum degree have linear Ramsey numbers. Alon \cite{Alon} proved that subdivided graphs have linear Ramsey numbers. In particular, this holds for every graph obtained from another graph by subdividing each edge at least once. Finally, Lee \cite{Lee} confirmed the conjecture of Burr and Erd\H{o}s.

For digraphs, the situation is different. Buci\'c, Letzter and Sudakov \cite{BLS} asked whether every acyclic digraph of bounded maximum degree has a linear oriented Ramsey number. Fox, He and Wigderson \cite{FHW} answered this question in the negative. They proved that for every $\Delta\ge 2$ and every sufficiently large $n$, there exists an acyclic digraph $H$ with $n$ vertices and maximum degree $\Delta$ such that $\vr(H)\ge n^{\Omega(\Delta^{2/3}/\log^{5/3}\Delta)}$. Moreover, Brada\v{c}, Morawski, Sudakov and Wigderson \cite{BMSWordered} constructed acyclic digraphs whose underlying graphs are $3$-degenerate and whose oriented Ramsey numbers are super-polynomial in the number of vertices. On the positive side, Fox, He and Wigderson \cite{FHW} obtained linear or nearly linear bounds for several natural families of acyclic digraphs of bounded maximum degree, and Brada\v{c}, Morawski, Sudakov and Wigderson \cite{BMSW} proved a linear bound for all acyclic digraphs of bounded maximum degree and bounded graded bandwidth.

Motivated by the theorem of Alon, it is natural to consider subdivisions. Subdivisions of digraphs in tournaments were studied by Gir\~ao, Popielarz and Snyder \cite{GPS}. Among other results, they proved that every tournament on $O(k^2\log^3 k)$ vertices contains the one-subdivision of $T_k$, that is, the digraph obtained from $T_k$ by replacing every arc with a directed path of length two, and they conjectured that $O(k^2)$ vertices suffice. Kim, Lee and Seo \cite{KLS} improved the bound to $O(k^2\log\log k)$. Later, Dragani\'c, Munh\'a Correia, Sudakov and Yuster \cite{DMSY} confirmed the conjecture by proving that $(2+o(1))k^2$ vertices suffice. Since the one-subdivision of $T_k$ has $k+\binom{k}{2}$ vertices, their bound is linear in the number of vertices and best possible up to a constant factor.

Note that every acyclic digraph $D$ on $k$ vertices without parallel arcs is a subdigraph of $T_k$. Hence the result in \cite{DMSY} implies that the one-subdivision of $D$ is contained in every tournament on $(2+o(1))k^2$ vertices. However, this bound is linear in the number of vertices of the one-subdivision only if $D$ has $\Omega(k^2)$ arcs. In the concluding remarks of \cite{DMSY}, the authors asked whether the oriented Ramsey number of the one-subdivision of every acyclic digraph is linear in its number of vertices. In this paper, we answer this question in the affirmative.

To state our results, we need the following definition. In this definition and in our results, the digraph $D$ is allowed to have parallel arcs, that is, distinct arcs with the same tail and the same head (such digraphs are called directed multigraphs in \cite{BJG}). In this case, the arcs of $D$ are counted with multiplicity.

\begin{definition}\label{def:sub}
Let $D$ be an acyclic digraph, where parallel arcs are allowed. A digraph $H$ is a {\em $(\ge 1)$-subdivision} of $D$ if $H$ is obtained from $D$ by replacing every arc $e$ of $D$ with a directed path of length at least two from the tail of $e$ to the head of $e$, where the internal vertices of these paths are new vertices and no two of these paths have an internal vertex in common. If all these paths have length exactly two, then $H$ is the {\em one-subdivision} of $D$, and we denote it by $\Sub(D)$.
\end{definition}

Note that $\Sub(D)$ has $|V(D)|+|A(D)|$ vertices, and that a $(\ge 1)$-subdivision of $D$ is an acyclic oriented graph even if $D$ has parallel arcs. Our first result is the following.

\begin{theorem}\label{thm:main}
Let $D$ be an acyclic digraph with $n$ vertices and $m$ arcs, where parallel arcs are allowed. Then
\[
\vr(\Sub(D))\le 26n+546m .
\]
\end{theorem}

Since $\Sub(D)$ has $n+m$ vertices, Theorem \ref{thm:main} answers the question of \cite{DMSY} in the affirmative. Moreover, since parallel arcs are allowed in Theorem \ref{thm:main}, it is not difficult to deduce the following more general result, in which the paths replacing the arcs may have different lengths.

\begin{theorem}\label{thm:general}
Let $H$ be a $(\ge 1)$-subdivision of an acyclic digraph, where parallel arcs are allowed. Then $\vr(H)\le 546|V(H)|$.
\end{theorem}

We make no attempt to optimize the constants in Theorems \ref{thm:main} and \ref{thm:general}. Since $\vr(H)\ge |V(H)|$ for every oriented graph $H$, Theorem \ref{thm:general} is best possible up to the constant factor. For $D=T_k$, Theorem \ref{thm:main} gives the linear bound of \cite{DMSY} with a worse constant. Theorem \ref{thm:general} can be viewed as an analogue for tournaments of the theorem of Alon \cite{Alon}. It also shows that each of the digraphs constructed by Fox, He and Wigderson \cite{FHW} has a linear oriented Ramsey number after each of its arcs is subdivided once. On the other hand, the digraphs constructed in \cite{BMSWordered} are obtained from the vertex set $\{1,2,\ldots,n\}$ by adding, for every triple $i<j<k$, a new vertex with in-neighbour $i$ and out-neighbours $j$ and $k$. They differ from one-subdivisions only in that every new vertex has two out-neighbours instead of one, but their oriented Ramsey numbers are super-polynomial.

We briefly describe the idea of the proof of Theorem \ref{thm:main}. Let $T$ be a tournament. To find a copy of $\Sub(D)$ in $T$, we have to choose a vertex $x_i$ of $T$ for every vertex $i$ of $D$, and a vertex in $\out(x_i)\cap\inn(x_j)$ for every arc of $D$ with tail $i$ and head $j$, such that all the chosen vertices are distinct. Here $\out(x)$ and $\inn(x)$ denote the out-neighbourhood and the in-neighbourhood of a vertex $x$ of $T$. The difficulty is to ensure that these sets admit distinct representatives outside the set of chosen branch vertices. We measure these sets by probability distributions on the vertex set of $T$. For such a distribution $p$, the score of a vertex $x$ is $p(\out(x))-p(\inn(x))$, and the pseudodistance between two vertices $x$ and $y$ is $p(\out(x)\triangle\out(y))$. Provided that no vertex has large weight, we prove the following. First, if the score of $x$ is at least the score of $y$, then either the set $\out(x)\cap\inn(y)$ has large weight, or $x$ and $y$ are close to each other. Second, every ball of small radius has small weight. Thus, for every arc of $D$, we would like the score of the image of its tail to be at least the score of the image of its head.

In order to guarantee this condition for all arcs of $D$ simultaneously, we use the following zero-sum game. Each of the two players chooses a vertex of $T$. If they choose distinct vertices $x$ and $y$, then the player whose vertex is the tail of the arc between $x$ and $y$ wins one unit from the other player, and if they choose the same vertex, then nobody wins. Note that if one player chooses a vertex according to a distribution $p$, then the expected gain of the other player when choosing a vertex $x$ is exactly the score of $x$. We consider the vertices of $D$ one by one in an acyclic ordering. For the $i$-th vertex, we choose a distribution $p_i$ which is an optimal strategy of this game when both players are only allowed to use distributions satisfying some capacity constraints determined by the previous steps, and we choose a set of candidates for the image of the $i$-th vertex in the support of $p_i$. The capacity constraints limit the total weight assigned to each tournament vertex over all steps. The optimality of $p_i$ guarantees that, with respect to $p_i$, the score of every candidate for the $i$-th vertex is at least the score of every candidate for a later vertex. Moreover, we choose the candidates for the $i$-th vertex in such a way that no ball of small radius contains many of them.

Next, we consider the vertices of $D$ in the reverse order and keep two candidates for each of them. For the $i$-th vertex, we keep two candidates $x$ which are good in the following sense: the sets $\out(x)\cap\inn(y)$, where $y$ ranges over the candidates kept for the out-neighbours of the $i$-th vertex, satisfy a Hall-type condition with respect to $p_i$. The two facts above allow us to bound the number of bad candidates and guarantee that at least two good candidates remain. Keeping two candidates per vertex allows us to reserve half of the available capacity for the branch vertices and half for the subdivision vertices. In a single application of Hall's theorem, we choose one candidate for each vertex of $D$ and a distinct subdivision vertex for each of the four possible choices of endpoints of every arc. We then retain only the subdivision vertices corresponding to the chosen endpoints.

The paper is organized as follows. In Section \ref{sec:prelim}, we introduce weightings of a tournament and prove some lemmas. In Section \ref{sec:key}, we prove the key lemma, which provides the distributions $p_i$ and the sets of candidates. We prove Theorem \ref{thm:main} in Section \ref{sec:proof} and Theorem \ref{thm:general} in Section \ref{sec:general}. In Section \ref{sec:remarks}, we discuss the optimal constant in Theorem \ref{thm:general}.

We remark that this paper is the result of merging two independent works. Similar results on the oriented Ramsey numbers of subdivisions of acyclic digraphs were obtained independently by two groups, namely by Ai, Shi and Yuster, and by Chen, Han and Lu. After learning of each other's work, the two groups decided to merge their works into the present paper.

\section{Preliminaries}\label{sec:prelim}

Throughout the rest of the paper, $T$ denotes a tournament with vertex set $V$. For a vertex $x\in V$, we use $\out(x)$ and $\inn(x)$ to denote the out-neighbourhood and the in-neighbourhood of $x$ in $T$, respectively. For two distinct vertices $x,y\in V$, we write $x\to y$ if $xy$ is an arc of $T$, and we let
\[
\Lambda(x,y)=\out(x)\cap\inn(y).
\]
In other words, $\Lambda(x,y)$ is the set of vertices $z$ such that $x\to z$ and $z\to y$. For a positive integer $n$, let $[n]=\{1,2,\ldots,n\}$.

\subsection{Weightings}

A {\em weighting} of $T$ is a function $p\colon V\to[0,1]$ such that $\sum_{z\in V}p(z)=1$. For a set $X\subseteq V$, let $p(X)=\sum_{z\in X}p(z)$. We call $p(X)$ the {\em weight} of $X$. The {\em support} of $p$ is the set $\supp(p)=\{z\in V: p(z)>0\}$. Let $p$ be a weighting of $T$. For $x,y\in V$, we define
\[
d_p(x)=p(\out(x)),\quad
\sigma_p(x)=p(\out(x))-p(\inn(x)),\quad
\delta_p(x,y)=p\bigl(\out(x)\triangle\out(y)\bigr).
\]
We call $\sigma_p(x)$ the {\em $p$-score} of $x$. Since $p(\out(x))+p(\inn(x))+p(x)=1$, we have
\[
\sigma_p(x)=2d_p(x)+p(x)-1 .
\]
Clearly, $\delta_p(x,x)=0$ and $\delta_p(x,y)=\delta_p(y,x)$ for all $x,y\in V$. Moreover, $\delta_p$ satisfies the triangle inequality, since $X\triangle Z\subseteq (X\triangle Y)\cup(Y\triangle Z)$ holds for any three sets $X$, $Y$ and $Z$. For a vertex $y\in V$ and a real number $\rho\ge 0$, let
\[
\cB_p(y,\rho)=\{u\in V:\delta_p(u,y)\le \rho\}.
\]
We call $\cB_p(y,\rho)$ the {\em ball} of radius $\rho$ centred at $y$.

We need the following two lemmas. The first one shows that if no vertex has large weight, then every ball of small radius has small weight.

\begin{lemma}\label{lem:ball}
Let $L>0$ be a real number and let $p$ be a weighting of $T$ such that $p(z)\le 1/L$ for every $z\in V$. Then for every $y\in V$ and every real number $\rho\ge 0$, we have
\[
p\bigl(\cB_p(y,\rho)\bigr)\le 4\rho+\frac{2}{L}.
\]
\end{lemma}

\begin{proof}
Let $B=\cB_p(y,\rho)$, $U=B\cap\out(y)$ and $W=B\setminus\out(y)$. For $u\in U$ we have $\inn(u)\cap U\subseteq\out(y)\setminus\out(u)$, so $p(\inn(u)\cap U)\le\rho$. Counting each unordered pair of distinct vertices of $U$ once gives
\[
\frac12 p(U)\bigl(p(U)-1/L\bigr)
\le \frac12\Bigl(p(U)^2-\sum_{u\in U}p(u)^2\Bigr)
=\sum_{u\in U}p(u)\,p(\inn(u)\cap U)
\le \rho\,p(U).
\]
Thus $p(U)\le 2\rho+1/L$. For $u\in W$ we have $\out(u)\cap W\subseteq\out(u)\setminus\out(y)$. The same calculation with out-neighbours gives $p(W)\le 2\rho+1/L$. Adding the two bounds proves the lemma.
\end{proof}

The second lemma shows that if the $p$-score of $x$ is at least the $p$-score of $y$ and the set $\Lambda(x,y)$ has small weight, then $x$ and $y$ are close to each other.

\begin{lemma}\label{lem:score}
Let $L>0$ be a real number and let $p$ be a weighting of $T$ such that $p(z)\le 1/L$ for every $z\in V$. If $x$ and $y$ are two distinct vertices of $T$ with $\sigma_p(x)\ge\sigma_p(y)$, then
\[
\delta_p(x,y)\le 2\,p\bigl(\Lambda(x,y)\bigr)+\frac{2}{L}.
\]
\end{lemma}

\begin{proof}
Since $\sigma_p(v)=2d_p(v)+p(v)-1$, the score inequality gives
$d_p(x)-d_p(y)\ge (p(y)-p(x))/2$. Moreover,
$\out(x)\setminus\out(y)\subseteq\Lambda(x,y)\cup\{y\}$. Hence
\begin{align*}
\delta_p(x,y)
&=2p\bigl(\out(x)\setminus\out(y)\bigr)-\bigl(d_p(x)-d_p(y)\bigr)\\
&\le 2p\bigl(\Lambda(x,y)\bigr)+2p(y)-\frac{p(y)-p(x)}{2}\\
&=2p\bigl(\Lambda(x,y)\bigr)+\frac{3p(y)+p(x)}{2}
\le 2p\bigl(\Lambda(x,y)\bigr)+\frac{2}{L}.\qedhere
\end{align*}
\end{proof}

\subsection{Weightings with capacity constraints}

Let $M_T$ be the matrix whose rows and columns are indexed by $V$ such that, for $x,y\in V$, the entry in row $x$ and column $y$ is $1$ if $x\to y$, is $-1$ if $y\to x$, and is $0$ if $x=y$. Clearly, $M_T$ is skew-symmetric. If we regard a weighting $p$ of $T$ as a column vector indexed by $V$, then
\[
(M_Tp)_x=p(\out(x))-p(\inn(x))=\sigma_p(x)\quad\text{for every }x\in V .
\]
Thus, $M_T$ is the payoff matrix of the following zero-sum game: each of the two players chooses a vertex of $T$, the player who chooses $x$ wins one unit from the player who chooses $y$ if $x\to y$, and nobody wins if they choose the same vertex. In this game, $\sigma_p(x)$ is the expected gain of a player who chooses $x$ when the other player chooses a vertex according to $p$. Since $M_T$ is skew-symmetric, the game is symmetric, and it is well known that the value of a symmetric zero-sum game is zero. We need the following version of this fact, in which the mixed strategies of both players are restricted to a polytope. Recall that a {\em polytope} is the convex hull of a non-empty finite set of points.

\begin{lemma}\label{lem:minimax}
Let $M$ be a real skew-symmetric matrix whose rows and columns are indexed by $V$, and let $\cP\subseteq\mathbb{R}^V$ be a polytope. Then there exists a point $p\in\cP$ such that $q^{\mathsf T}Mp\le 0$ for every $q\in\cP$.
\end{lemma}

\begin{proof}
By von Neumann's minimax theorem \cite{vonNeumann} applied to the finite game on the vertices of $\cP$ (whose mixed strategies give all points of $\cP$), we have
\[
\min_{p\in\cP}\max_{q\in\cP} q^{\mathsf T}Mp
=\max_{q\in\cP}\min_{p\in\cP} q^{\mathsf T}Mp
=0.
\]
Indeed, taking $p=q$ shows that the left-hand side is non-negative and the middle expression is non-positive, since $q^{\mathsf T}Mq=0$. Any minimizer on the left has the required property.
\end{proof}

A {\em capacity function} on $T$ is a function $f\colon V\to[0,1]$. For a capacity function $f$, let $f(V)=\sum_{z\in V}f(z)$. For a capacity function $f$ and a real number $L>0$, let $\cP(f,L)$ be the set of all weightings $p$ of $T$ such that $L\,p(z)\le f(z)$ for every $z\in V$. Suppose that $f(V)\ge L$. Then the function which maps every $z\in V$ to $f(z)/f(V)$ is a weighting in $\cP(f,L)$. Thus, $\cP(f,L)$ is a non-empty bounded set defined by finitely many linear equations and inequalities, and hence it is a polytope.

\begin{lemma}\label{lem:equilibrium}
Let $f$ be a capacity function on $T$ and let $L>0$ be a real number such that $f(V)\ge L$. Then there exists a weighting $p\in\cP(f,L)$ with the following property: if $x,y\in V$ satisfy $p(x)>0$ and $L\,p(y)<f(y)$, then $\sigma_p(x)\ge\sigma_p(y)$.
\end{lemma}

\begin{proof}
By Lemma \ref{lem:minimax} applied to the matrix $M_T$ and the polytope $\cP(f,L)$, there exists $p\in\cP(f,L)$ such that $q^{\mathsf T}M_Tp\le 0$ for every $q\in\cP(f,L)$. We show that $p$ has the required property. Let $x,y\in V$ be such that $p(x)>0$ and $L\,p(y)<f(y)$. We may assume that $x\ne y$. Choose a real number $\varepsilon>0$ such that $\varepsilon\le p(x)$ and $L(p(y)+\varepsilon)\le f(y)$. Let $q$ be the function obtained from $p$ by moving weight $\varepsilon$ from $x$ to $y$, that is, $q(x)=p(x)-\varepsilon$, $q(y)=p(y)+\varepsilon$ and $q(z)=p(z)$ for every $z\in V\setminus\{x,y\}$. Then $q\in\cP(f,L)$, and therefore
\[
0\ge q^{\mathsf T}M_Tp=p^{\mathsf T}M_Tp-\varepsilon\,(M_Tp)_x+\varepsilon\,(M_Tp)_y=\varepsilon\bigl(\sigma_p(y)-\sigma_p(x)\bigr),
\]
where $p^{\mathsf T}M_Tp=0$ since $M_T$ is skew-symmetric. Thus, $\sigma_p(x)\ge\sigma_p(y)$.
\end{proof}

In the proof of Theorem \ref{thm:main}, we will apply Lemma \ref{lem:equilibrium} several times with different capacity functions. The capacity constraints guarantee that no vertex of $T$ has large weight, as required in Lemmas \ref{lem:ball} and \ref{lem:score}, and that no vertex of $T$ receives too much weight in total from the weightings chosen in different steps.

\section{The key lemma}\label{sec:key}

In this section, we prove a lemma which will be used in the proof of Theorem \ref{thm:main} to choose the weightings and the candidates for the images of the vertices of $D$. We need the following definition.

\begin{definition}\label{def:scattered}
Let $p$ be a weighting of $T$ and let $L>0$ be a real number. A set $S\subseteq V$ is called {\em $(p,L)$-scattered} if
\[
\bigl|S\cap\cB_p(y,t/L)\bigr|\le t+1
\]
for every $y\in V$ and every integer $t\ge 0$.
\end{definition}

\begin{lemma}\label{lem:scattered}
Let $h$ be a positive integer and let $L=12h$. Let $p$ be a weighting of $T$ such that $p(z)\le 1/L$ for every $z\in V$. Then $\supp(p)$ contains a $(p,L)$-scattered set of size $h$.
\end{lemma}

\begin{proof}
Note that the empty set is $(p,L)$-scattered. Thus, it suffices to prove the following statement: if $S\subseteq\supp(p)$ is a $(p,L)$-scattered set with $|S|\le h-1$, then there exists a vertex $z\in\supp(p)\setminus S$ such that $S\cup\{z\}$ is $(p,L)$-scattered.

Let $S$ be such a set. A pair $(y,t)$, where $y\in V$ and $t\ge 0$ is an integer, is called {\em tight} if $|S\cap\cB_p(y,t/L)|=t+1$. If $(y,t)$ is tight, then $t\le |S|-1$. Thus, the number of tight pairs is finite. Let $R$ be the union of the balls $\cB_p(y,t/L)$ over all tight pairs $(y,t)$. We first prove that
\[
p(R)\le \frac{12\,|S|}{L}.
\]
This is trivial if there is no tight pair, so we may assume that there is at least one tight pair. Let $(y_1,t_1),(y_2,t_2),\ldots,(y_q,t_q)$ be all the tight pairs, where $t_1\ge t_2\ge\cdots\ge t_q$, and let $B_k=\cB_p(y_k,t_k/L)$ for every $k\in[q]$. We choose a set $K\subseteq[q]$ as follows. We consider $k=1,2,\ldots,q$ in this order, and we add $k$ to $K$ if $B_k$ is disjoint from $B_l$ for every $l<k$ which has been added to $K$. Then the balls $B_l$, $l\in K$, are pairwise disjoint. Since $(y_l,t_l)$ is tight, the ball $B_l$ contains exactly $t_l+1$ vertices of $S$. Therefore,
\[
\sum_{l\in K}(t_l+1)\le |S| .
\]
Let $k\in[q]$. By the choice of $K$, there exists $l\in K$ with $l\le k$ such that $B_k\cap B_l\ne\emptyset$ (if $k\in K$, then we take $l=k$). Note that $t_l\ge t_k$. Let $w\in B_k\cap B_l$. For every $u\in B_k$, by the triangle inequality, we have
\[
\delta_p(u,y_l)\le\delta_p(u,y_k)+\delta_p(y_k,w)+\delta_p(w,y_l)\le\frac{t_k+t_k+t_l}{L}\le\frac{3t_l}{L}.
\]
Thus, $B_k\subseteq\cB_p(y_l,3t_l/L)$. It follows that $R$ is contained in the union of the balls $\cB_p(y_l,3t_l/L)$, $l\in K$. By Lemma \ref{lem:ball}, the ball $\cB_p(y_l,3t_l/L)$ has weight at most $12t_l/L+2/L\le 12(t_l+1)/L$. Hence
\[
p(R)\le\frac{12}{L}\sum_{l\in K}(t_l+1)\le\frac{12\,|S|}{L}.
\]

Since $|S|<h=L/12$, we have $p(R)<1$. Choose $z\in\supp(p)\setminus R$. For each $s\in S$, the pair $(s,0)$ is tight, so $S\subseteq R$ and hence $z\notin S$. Every ball $\cB_p(y,t/L)$ containing $z$, with $t$ a non-negative integer, contains at most $t$ vertices of $S$, since otherwise $(y,t)$ would be tight. Thus $S\cup\{z\}$ is $(p,L)$-scattered.
\end{proof}

Now we are ready to prove the main result of this section.

\begin{lemma}\label{lem:alloc}
Let $h_1,h_2,\ldots,h_n$ be positive integers and let $L_i=12h_i$ for every $i\in[n]$. Suppose that $|V|\ge 13\sum_{i=1}^nh_i$. Then there exist weightings $p_1,p_2,\ldots,p_n$ of $T$ and pairwise disjoint sets $S_1,S_2,\ldots,S_n\subseteq V$ such that $|S_i|=h_i$ and $S_i\subseteq\supp(p_i)$ for every $i\in[n]$, and the following hold.
\begin{itemize}
\item[\rm (i)] For every $z\in V$, we have $\sum_{i=1}^nL_i\,p_i(z)\le 1$. In particular, $p_i(z)\le 1/L_i$ for every $i\in[n]$ and every $z\in V$.
\item[\rm (ii)] If $1\le i<j\le n$, $x\in S_i$ and $y\in S_j$, then $\sigma_{p_i}(x)\ge\sigma_{p_i}(y)$.
\item[\rm (iii)] For every $i\in[n]$, the set $S_i$ is $(p_i,L_i)$-scattered.
\end{itemize}
\end{lemma}

\begin{proof}
We choose $p_i$ and $S_i$ one by one for $i=1,2,\ldots,n$ in this order. In the process, we also define capacity functions $f_0,f_1,\ldots,f_n$ on $T$. Let $f_0(z)=1$ for every $z\in V$. Let $i\in[n]$ and suppose that $f_{i-1}$ has been defined such that
\[
f_{i-1}(V)\ge |V|-\sum_{j=1}^{i-1}(L_j+h_j).
\]
Note that this holds for $i=1$. Since $L_j+h_j=13h_j$ for every $j\in[n]$ and $|V|\ge 13\sum_{j=1}^nh_j$, we have $f_{i-1}(V)\ge 13\sum_{j=i}^nh_j\ge 13h_i=L_i+h_i\ge L_i$. Thus, by Lemma \ref{lem:equilibrium}, there exists a weighting $p_i\in\cP(f_{i-1},L_i)$ such that $\sigma_{p_i}(x)\ge\sigma_{p_i}(y)$ for all $x,y\in V$ with $p_i(x)>0$ and $L_i\,p_i(y)<f_{i-1}(y)$. Since $f_{i-1}(z)\le 1$, we have $p_i(z)\le 1/L_i$ for every $z\in V$. By Lemma \ref{lem:scattered}, there exists a $(p_i,L_i)$-scattered set $S_i\subseteq\supp(p_i)$ of size $h_i$. For every $z\in V$, we define
\[
f_i(z)=
\begin{cases}
0, & \text{if } z\in S_i,\\
f_{i-1}(z)-L_i\,p_i(z), & \text{if } z\notin S_i .
\end{cases}
\]
Since $p_i\in\cP(f_{i-1},L_i)$, we have $0\le f_i(z)\le f_{i-1}(z)$ for every $z\in V$. In particular, $f_i$ is a capacity function. Moreover,
\[
f_{i-1}(V)-f_i(V)=\sum_{z\in V\setminus S_i}L_i\,p_i(z)+\sum_{z\in S_i}f_{i-1}(z)\le L_i+h_i ,
\]
and thus $f_i(V)\ge |V|-\sum_{j=1}^{i}(L_j+h_j)$. Therefore, the process can be continued until $p_n$ and $S_n$ are chosen.

By construction, $S_i\subseteq\supp(p_i)$, $|S_i|=h_i$ and (iii) holds. For every $z\in V$, the definition of $f_i$ and the feasibility of $p_i$ give $L_i\,p_i(z)\le f_{i-1}(z)-f_i(z)$, with equality whenever $z\notin S_i$. Summing over $i$ gives (i).

Finally, let $i<j$ and $y\in S_j$. Since the capacities are non-increasing,
\[
f_i(y)\ge f_{j-1}(y)\ge L_j\,p_j(y)>0.
\]
Thus $y\notin S_i$, proving pairwise disjointness. Moreover, $L_i\,p_i(y)=f_{i-1}(y)-f_i(y)<f_{i-1}(y)$. Since $p_i(x)>0$ for every $x\in S_i$, the choice of $p_i$ gives (ii).
\end{proof}

\section{Proof of Theorem \ref{thm:main}}\label{sec:proof}

\begin{proof}[Proof of Theorem \ref{thm:main}]
Let $D$ be an acyclic digraph with $n$ vertices and $m$ arcs, where parallel arcs are allowed. Since $D$ is acyclic, it has an acyclic ordering of its vertices. Thus, we may assume that $V(D)=[n]$ and that $i<j$ for every arc of $D$ with tail $i$ and head $j$. For an arc $e$ of $D$, we use $e^-$ and $e^+$ to denote the tail and the head of $e$, respectively. Thus, $e^-<e^+$. For every $i\in[n]$, let $A_i$ be the set of arcs of $D$ with tail $i$ and let $r_i=|A_i|$. Then $\sum_{i=1}^nr_i=m$. For every $i\in[n]$, let
\[
h_i=42r_i+2\quad\text{and}\quad L_i=12h_i .
\]
Then $13\sum_{i=1}^nh_i=26n+546m$.

Let $T$ be a tournament with vertex set $V$ such that $|V|\ge 26n+546m$. We will show that $T$ contains a copy of $\Sub(D)$. To this end, it suffices to find distinct vertices $x_i$, $i\in[n]$, and $w_e$, $e\in A(D)$, of $T$ such that $x_{e^-}\to w_e$ and $w_e\to x_{e^+}$ for every arc $e$ of $D$.

By Lemma \ref{lem:alloc}, there exist weightings $p_1,p_2,\ldots,p_n$ of $T$ and pairwise disjoint sets $S_1,S_2,\ldots,S_n$ of vertices of $T$ such that $|S_i|=h_i$ for every $i\in[n]$ and (i), (ii) and (iii) of Lemma \ref{lem:alloc} hold. We call the vertices of $S_i$ the {\em candidates} for $i$.

We first choose a set $C_i\subseteq S_i$ of two candidates for every $i\in[n]$. We choose these sets one by one for $i=n,n-1,\ldots,1$ in this order. Let $i\in[n]$ and suppose that $C_j$ has been chosen for every $j>i$. Let
\[
Y_i=\bigl\{(e,y):\ e\in A_i,\ y\in C_{e^+}\bigr\}.
\]
Then $|Y_i|=2r_i$. Note that if $D$ has parallel arcs, then different elements of $Y_i$ may have the same second coordinate. Let $x\in S_i$. For every $(e,y)\in Y_i$, we have $y\in S_{e^+}$ and $e^+>i$, and so $x\ne y$ since $S_i$ and $S_{e^+}$ are disjoint. Thus, for a set $F\subseteq Y_i$, we may define
\[
\Lambda(x,F)=\bigcup_{(e,y)\in F}\Lambda(x,y).
\]
We say that $x$ is {\em good} if
\[
|F|\le\frac{L_i}{4}\,p_i\bigl(\Lambda(x,F)\bigr)\quad\text{for every }F\subseteq Y_i ,
\]
and {\em bad} otherwise.

\begin{claim}\label{cl:bad}
At most $42r_i$ vertices of $S_i$ are bad.
\end{claim}

\begin{proof}[Proof of Claim \ref{cl:bad}]
Let $X$ be the set of bad vertices of $S_i$. For every $x\in X$, there exists a set $F_x\subseteq Y_i$ such that
\[
|F_x|>\frac{L_i}{4}\,p_i\bigl(\Lambda(x,F_x)\bigr).
\]
We fix such a set $F_x$ for every $x\in X$, and let $s_x=|F_x|$ and $t_x=8s_x+2$. Clearly, $s_x\ge 1$. Let $\cB_x=\cB_{p_i}(x,t_x/L_i)$.

We first show that $y\in\cB_x$ for every $x\in X$ and every $(e,y)\in F_x$. Since $\Lambda(x,y)\subseteq\Lambda(x,F_x)$, we have $p_i(\Lambda(x,y))<4s_x/L_i$. Since $x\in S_i$, $y\in S_{e^+}$ and $e^+>i$, we have $\sigma_{p_i}(x)\ge\sigma_{p_i}(y)$ by (ii) of Lemma \ref{lem:alloc}. Moreover, $p_i(z)\le 1/L_i$ for every $z\in V$ by (i) of Lemma \ref{lem:alloc}. Thus, by Lemma \ref{lem:score}, we have
\[
\delta_{p_i}(x,y)\le 2\,p_i\bigl(\Lambda(x,y)\bigr)+\frac{2}{L_i}<\frac{8s_x+2}{L_i}=\frac{t_x}{L_i},
\]
and so $y\in\cB_x$.

Next, we choose a set $X^*\subseteq X$ as follows. We consider the vertices of $X$ one by one in non-increasing order of $s_x$, and we add a vertex $x$ to $X^*$ if $\cB_x$ is disjoint from $\cB_{x'}$ for every vertex $x'$ which has already been added to $X^*$. Then the balls $\cB_{x'}$, $x'\in X^*$, are pairwise disjoint. Moreover, for every $x\in X$, there exists $x'\in X^*$ such that $s_{x'}\ge s_x$ and $\cB_x\cap\cB_{x'}\ne\emptyset$ (if $x\in X^*$, then we take $x'=x$). For such $x$ and $x'$, we have $t_{x'}\ge t_x$. Let $w\in\cB_x\cap\cB_{x'}$. Then
\[
\delta_{p_i}(x,x')\le\delta_{p_i}(x,w)+\delta_{p_i}(w,x')\le\frac{t_x+t_{x'}}{L_i}\le\frac{2t_{x'}}{L_i}.
\]
Thus,
\[
X\subseteq\bigcup_{x'\in X^*}\Bigl(S_i\cap\cB_{p_i}\bigl(x',2t_{x'}/L_i\bigr)\Bigr).
\]
Since $S_i$ is $(p_i,L_i)$-scattered by (iii) of Lemma \ref{lem:alloc}, for every $x'\in X^*$ the set $S_i\cap\cB_{p_i}(x',2t_{x'}/L_i)$ has at most $2t_{x'}+1=16s_{x'}+5\le 21s_{x'}$ vertices. Therefore,
\[
|X|\le 21\sum_{x'\in X^*}s_{x'} .
\]

Finally, we show that the sets $F_{x'}$, $x'\in X^*$, are pairwise disjoint. Suppose to the contrary that $(e,y)\in F_{x'}\cap F_{x''}$ for two distinct vertices $x',x''\in X^*$. Then $y\in\cB_{x'}\cap\cB_{x''}$ by the first part of the proof, which contradicts the fact that $\cB_{x'}$ and $\cB_{x''}$ are disjoint. Since $F_{x'}\subseteq Y_i$ for every $x'\in X^*$, we have $\sum_{x'\in X^*}s_{x'}\le|Y_i|=2r_i$. Therefore, $|X|\le 42r_i$. This proves Claim \ref{cl:bad}.
\end{proof}

Since $|S_i|=42r_i+2$, by Claim \ref{cl:bad}, there are at least two good vertices in $S_i$. Let $C_i$ be a set of two good vertices of $S_i$. (Note that if $r_i=0$, then $Y_i=\emptyset$ and every vertex of $S_i$ is good.) This completes the choice of $C_1,C_2,\ldots,C_n$. Since $C_i\subseteq S_i$ for every $i\in[n]$, the sets $C_1,C_2,\ldots,C_n$ are pairwise disjoint.

It remains to choose one vertex in each $C_i$ and the subdivision vertices for all arcs of $D$. Consider a bipartite graph $G$ with partite sets $\cW$ and $V$ defined as follows. The set $\cW$ consists of a vertex $\beta_i$ for every $i\in[n]$ and a vertex $\gamma(e,x,y)$ for every arc $e$ of $D$ and all $x\in C_{e^-}$ and $y\in C_{e^+}$. The vertex $\beta_i$ is adjacent to the two vertices of $C_i$, and the vertex $\gamma(e,x,y)$ is adjacent to all the vertices of $\Lambda(x,y)$. For a set $Q\subseteq\cW$, let $N_G(Q)$ be the set of vertices of $V$ which are adjacent to at least one vertex of $Q$.

\begin{claim}\label{cl:hall}
For every set $Q\subseteq\cW$, we have $|N_G(Q)|\ge|Q|$.
\end{claim}

\begin{proof}[Proof of Claim \ref{cl:hall}]
Let $Q\subseteq\cW$ and let $U=N_G(Q)$. Let $Q_0$ be the set of vertices $\beta_i$ in $Q$. If $\beta_i\in Q_0$, then $C_i\subseteq U$. Since the sets $C_1,C_2,\ldots,C_n$ are pairwise disjoint and each of them has two vertices, we have
\[
|Q_0|\le\frac{|U|}{2}.
\]
Now let $i\in[n]$ and $x\in C_i$. Let $Q_x$ be the set of vertices of $Q$ of the form $\gamma(e,x,y)$. Note that $e\in A_i$ and $y\in C_{e^+}$ for every such vertex. Let $F=\{(e,y):\gamma(e,x,y)\in Q_x\}$. Then $F\subseteq Y_i$ and $|F|=|Q_x|$. Since $\gamma(e,x,y)$ is adjacent to all the vertices of $\Lambda(x,y)$, we have $\Lambda(x,F)\subseteq U$. Since $x$ is good, we have
\[
|Q_x|=|F|\le\frac{L_i}{4}\,p_i\bigl(\Lambda(x,F)\bigr)\le\frac{L_i}{4}\,p_i(U).
\]
Every vertex of $Q\setminus Q_0$ belongs to exactly one of the sets $Q_x$, where $x\in C_1\cup C_2\cup\cdots\cup C_n$. Since $|C_i|=2$ for every $i\in[n]$, summing the above inequality over all $i\in[n]$ and all $x\in C_i$ and using (i) of Lemma \ref{lem:alloc}, we obtain
\[
|Q\setminus Q_0|\le\frac12\sum_{i=1}^nL_i\,p_i(U)=\frac12\sum_{z\in U}\sum_{i=1}^nL_i\,p_i(z)\le\frac{|U|}{2}.
\]
Therefore, $|Q|=|Q_0|+|Q\setminus Q_0|\le|U|$. This proves Claim \ref{cl:hall}.
\end{proof}

By Claim \ref{cl:hall} and Hall's theorem, $G$ has a matching which covers all the vertices of $\cW$. For every $i\in[n]$, let $x_i$ be the vertex matched to $\beta_i$. Then $x_i\in C_i$. For every arc $e$ of $D$, let $w_e$ be the vertex matched to $\gamma(e,x_{e^-},x_{e^+})$. Then $w_e\in\Lambda(x_{e^-},x_{e^+})$, that is, $x_{e^-}\to w_e$ and $w_e\to x_{e^+}$. Since the vertices $x_i$, $i\in[n]$, and $w_e$, $e\in A(D)$, are matched to distinct vertices of $\cW$, they are pairwise distinct. Thus, these vertices form a copy of $\Sub(D)$ in $T$, in which $x_i$ is the image of the vertex $i$ of $D$ and $w_e$ is the image of the subdivision vertex of the arc $e$. Since $T$ is an arbitrary tournament on at least $26n+546m$ vertices, we have $\vr(\Sub(D))\le 26n+546m$. This completes the proof of Theorem \ref{thm:main}.
\end{proof}

\section{Proof of Theorem \ref{thm:general}}\label{sec:general}

\begin{proof}[Proof of Theorem \ref{thm:general}]
Let $H$ be a $(\ge 1)$-subdivision of an acyclic digraph $D$, where parallel arcs are allowed. For every arc $e$ of $D$, let $k_e\ge 1$ be the number of internal vertices of the path of $H$ which replaces $e$. Let $D'$ be the digraph obtained from $D$ by replacing every arc $e$ with $k_e$ parallel arcs. Then $D'$ is acyclic and $\Sub(D')$ has $|V(D')|+|A(D')|=|V(H)|$ vertices. Let $T$ be a tournament on at least $546|V(H)|$ vertices. Since $26|V(D')|+546|A(D')|\le 546|V(H)|$, by Theorem \ref{thm:main} we may assume that $\Sub(D')$ is a subdigraph of $T$. Let $e$ be an arc of $D$ with tail $u$ and head $v$. Then the $k_e$ subdivision vertices of the arcs of $D'$ which replace $e$ are out-neighbours of $u$ and in-neighbours of $v$ in $T$. By a classical theorem of R\'edei \cite{Redei}, the subtournament of $T$ induced by these $k_e$ vertices contains a Hamiltonian path, and this path together with $u$ and $v$ forms a directed path from $u$ to $v$ with exactly $k_e$ internal vertices. These paths, taken over all arcs $e$ of $D$, are internally disjoint, and together with the images of any isolated vertices of $D$ they form a copy of $H$ in $T$. Therefore, $\vr(H)\le 546|V(H)|$.
\end{proof}

\section{Concluding remarks}\label{sec:remarks}

How small can the constant in Theorem \ref{thm:general} be? When parallel arcs are allowed, even a digraph on two vertices shows that the constant must be at least $4$.

Let $q=3^{2j+1}=4k+3$ for some positive integer $j$, and let $T$ be the Paley tournament on $\mathbb{F}_q$, where $x\to y$ if and only if $y-x$ is a nonzero square. Recall that $T$ is doubly regular. Indeed, every vertex has out-degree $2k+1$, and the affine maps $z\mapsto az+b$ with $a$ a nonzero square act transitively on the arcs of $T$. Thus every pair of distinct vertices has the same number of common out-neighbours, which by double counting is $q\binom{2k+1}{2}/\binom{q}{2}=k$. Hence, if $x\to y$, then
\[
|\Lambda(x,y)|=(2k+1)-k-1=k
\quad\text{and}\quad
|\Lambda(y,x)|=(2k+1)-k=k+1.
\]

Now let $D$ consist of two vertices $u,v$ and $k+2$ parallel arcs from $u$ to $v$, and let $H=\Sub(D)$. A copy of $H$ in $T$ would require an ordered pair $x,y$ with $|\Lambda(x,y)|\ge k+2$, which is impossible. Since $|V(H)|=k+4$, we obtain
\[
\vr(H)\ge 4k+4=4|V(H)|-12.
\]
We conjecture that the constant $4$ is asymptotically optimal.

\begin{conjecture}\label{conj:four}
For every $\varepsilon>0$ there exists $n_0$ such that if $H$ is a $(\ge 1)$-subdivision of an acyclic digraph, possibly with parallel arcs, and $|V(H)|\ge n_0$, then
\[
\vr(H)\le (4+\varepsilon)|V(H)|.
\]
\end{conjecture}

One can show that $\vr(H)\le 4|V(H)|$ whenever $H$ is a $(\ge 1)$-subdivision of a transitive triangle or of an arbitrarily oriented star, with arbitrary positive arc multiplicities in both cases.

\section{AI disclosure}
Ai, Shi and Yuster made extensive use of ChatGPT (OpenAI, model 6.2-Sol)
in developing the proof of the main result presented in this paper.
Chen, Han and Lu developed their work with the help of ChatGPT 6 Pro; they digested, rewrote and checked their proofs, and they also used ChatGPT 6 for polishing the writing of their manuscript.
All authors have independently verified the arguments presented in this paper
and take full responsibility for its mathematical content and correctness.

\section*{Acknowledgments}
The authors thank Fankang He, Seonghyuk Im, and Hyunwoo Lee for helpful discussions.

This research was supported by National Key R\&D Program of China under grant number 2024YFA1013900, NSFC under grant number 12471327, and Stability Support Program for Basic Research under grant number WZJC202601003. JA was partially supported by the National Natural Science Foundation of China (No. 12522117) and the Fundamental and Interdisciplinary Disciplines Breakthrough Plan of the Ministry of Education of China (JYB2025XDXM207). JH was partially supported by the National Natural Science Foundation of China (12371341) and the Fundamental Research Funds for the Central Universities. YS was partially supported by the National Natural Science Foundation of China (No. 12431013).

\end{document}